\documentclass[11pt,a4paper]{article}
\usepackage[T1]{fontenc}
\usepackage{lmodern,amsmath,amssymb,amsthm}
\usepackage[margin=27mm,top=25mm,bottom=26mm,headheight=14pt]{geometry}
\usepackage{xcolor}
\definecolor{ink}{RGB}{18,65,75}
\usepackage[colorlinks=true,urlcolor=ink,citecolor=ink,linkcolor=ink]{hyperref}
\hypersetup{pdftitle={Nilpotent approximation and quasinilpotent lifting in C*-algebras}}
\newtheorem{theorem}{Theorem}
\newtheorem{lemma}[theorem]{Lemma}
\newtheorem{proposition}[theorem]{Proposition}
\newtheorem{corollary}[theorem]{Corollary}
\newcommand{\norm}[1]{\lVert#1\rVert}
\newcommand{\C}{\mathbb C}
\newcommand{\Nil}{\operatorname{Nil}}\newcommand{\dist}{\operatorname{dist}}
\numberwithin{equation}{section}\hypersetup{pdfauthor={Hantao Liu; Qing Guo}}
\begin{document}
\thispagestyle{plain}
\begin{center}
{\LARGE\bfseries Nilpotent approximation and quasinilpotent lifting\\[3pt] in $C^*$-algebras\par}
\vspace{9pt}
{\large Hantao Liu\textsuperscript{1,*}\quad Qing Guo\textsuperscript{2,*}\par}
{\small\textsuperscript{1} CNPC Chuanqing Drilling Engineering Company Limited, China\par}
{\small\textsuperscript{2} College of Energy Engineering, Zhejiang University, Hangzhou, China\par}
{\small Hantao Liu: \href{mailto:lshanht@foxmail.com}{\texttt{lshanht@foxmail.com}}\quad Qing Guo: \href{mailto:12627079@zju.edu.cn}{\texttt{12627079@zju.edu.cn}}\par}
{\small *These authors contributed equally and share first authorship.\par}
\vspace{4pt}
{\small Preprint: \href{https://arxiv.org/abs/2612.28857}{arXiv:2612.28857}}
\end{center}
\begin{abstract}
Every quasinilpotent element of a quotient of a complex $C^*$-algebra
has a quasinilpotent lift of the same norm. We also prove that the distance
from an element to the nilpotents is at most its spectral radius. Neither assertion
requires a unit or separability. A triangular cutoff from a positive
weight gives the sharp distance bound. Its continuity and compatibility
with quotient maps give a path of quasinilpotents back to the prescribed
quotient value, staying close to that value throughout. We transfer
finitely many strict power bounds between endpoint lifts and iterate
with summable displacements.
\end{abstract}
\smallskip\noindent
Our main goal is to lift a quasinilpotent through an arbitrary quotient
without increasing its norm (Theorem~\ref{main}). We start with the
approximation estimate because the construction that proves it supplies
the return paths used in the lifting argument.
\section{The distance problem}
Let $A$ be a complex $C^*$-algebra, possibly without identity. Write
$\Nil(A)=\{b\in A:b^m=0\text{ for some }m\ge1\}$ and denote by $r(a)$
the spectral radius in the unitization. Adjoining a new identity to an
already unital algebra may add zero to the spectrum and leaves the radius
unchanged.

\begin{theorem}\label{distance}
For every $a\in A$,
\[
              \dist(a,\Nil(A))\le r(a).
\]
The constant one is optimal, even for $A=\C$.
\end{theorem}

\begin{corollary}\label{closure}
If $r(a)=0$, then for every $\varepsilon>0$ there is a nilpotent $b\in A$
with $\norm{a-b}<\varepsilon$.
\end{corollary}

Theorem~\ref{distance} answers the distance question in Apostol and Salinas
\cite[Problem 2, p.~334]{AS} for all $C^*$-algebras.
Corollary~\ref{closure} gives an affirmative answer to Marcoux
\cite[Problem 1.1]{M}. These statements do not characterize the entire
closure of the nilpotents or specify a rate of approximation in terms of
the nilpotency order.

\paragraph{Related work.}
A Lean proof for the unital case of Corollary~\ref{closure} was posted
in the Left to Solve project \cite{LTS}. It uses dyadic spectral bands.
Aznay, Chabbabi and Zariouh \cite[Theorem 1]{ACZ} obtain precisely
Theorem~\ref{distance}, including the nonunital case. Both their proof
and ours use triangular truncation and a row--column estimate.
They use an infinite weight series and a shifted denominator; we use a
finite sum and a variable mesh. We include the details to track the
cutoff as the weight varies and under quotient maps.
\section{The lifting question}
Write $r(x)$ for spectral radius, computed after adjoining an identity
when necessary. An element is quasinilpotent if $r(x)=0$.

\begin{theorem}\label{main}
Let $\pi:A\to B$ be a surjective $*$-homomorphism of complex
$C^*$-algebras. For every $b\in B$ with $r(b)=0$ there is $a\in A$ with
\[
                  \pi a=b,\qquad r(a)=0,\qquad \norm a=\norm b .
\]
Neither algebra need be unital or separable.
\end{theorem}

Murphy, Smyth and West \cite[p.~41, last question]{MSW} asked whether
each $x\in A$ admits a perturbation $y$ in a given closed two-sided
ideal $I$ with $r(x+y)=r(x+I)$. They traced the case $r(x+I)>0$
to Akemann and Pedersen \cite[Theorem~3.8]{AP} and singled out the
case $r(x+I)=0$. This last case is precisely the existence question
asked again by Somerset \cite{S}: a lift of $x+I$ differs from $x$
by an element of $I$. Theorem~\ref{main} also attains the quotient norm.

For the Calkin quotient, existence follows from West's decomposition
of a Riesz operator into a quasinilpotent and a compact operator
\cite{West}. In general, the closure relation in \cite[Corollary 2]{ACZ}
allows approximation by elements whose images are nilpotent. It does
not supply a quasinilpotent in a prescribed fibre.

Legg \cite{Legg} proved a related decomposition theorem in an arbitrary
$C^*$-algebra: if an element is quasinilpotent modulo a two-sided ideal
of algebraic elements, then it is the sum of a quasinilpotent element
and an element of that ideal. Thus the existence part is known for that
class of ideals. Theorem~\ref{main} treats arbitrary closed kernels and
additionally attains the quotient norm.

Loring and
Shulman \cite[Theorem 2.2]{LS} proved that any prescribed finite initial
list of power norms can be attained by a lift. In particular, a prescribed
nilpotency order can be preserved. For a quasinilpotent element that is
not nilpotent, lifts chosen separately for longer lists need not converge.
Nor would convergence of nilpotents by itself force spectral radius zero.

\paragraph{Why the two questions belong together.}
Suppose that $b$ is quasinilpotent but not nilpotent. No nilpotent in
$A$ can map to $b$. Yet the elements that will converge to our lift
are nilpotents. At each step we allow a small error in the quotient
and keep a path along which we can correct it. The path matters:
two nearby quasinilpotents need not be joined by a line segment of
quasinilpotents. For example, the midpoint of the two matrix units
$e_{12}$ and $e_{21}$ in $M_2(\C)$ has eigenvalues $\pm1/2$.
Scaling both units makes the endpoints arbitrarily close.

Start with a quasinilpotent $x$ and a path $q$ of quasinilpotents
from $\pi x$ to $b$. One step has the following form:
\[
\begin{array}{ccccc}
 x & \xrightarrow{\ \text{transfer}\ } & y
       & \xrightarrow{\ \text{cutoff}\ } & x'\\[-1pt]
 \pi\downarrow &&\pi\downarrow &&\pi\downarrow\\[-1pt]
 \pi x & \xrightarrow{\qquad q\qquad} & b
       & \xleftarrow{\qquad q'\qquad} & \pi x'.
\end{array}
\]
The upper arrows denote choices of elements, not paths in $A$.
The middle element $y$ lifts $b$ exactly but is only required to
pass finitely many strict tests on its powers. The cutoff makes $x'$
nilpotent. Its formula, rather than the distance estimate alone,
gives the new path $q'$ back to $b$: it depends continuously on a
positive weight and commutes with the quotient map.

Sections~\ref{sec:weight}--\ref{sec:distance} construct the cutoff
and prove the sharp distance bound. Sections~\ref{sec:stable}
and~\ref{sec:transfer} give the transfer along $q$.
Sections~\ref{sec:return} and~\ref{sec:iteration} combine the two
operations, keeping each earlier test while adding a new one.
We arrange summable displacements in $A$; norm attainment comes only
after passage to the limit, by a similarity as in \cite[Theorem 1]{O}.

\section{A finite positive weight}\label{sec:weight}
First work in a unital $C^*$-algebra. We use the following elementary form
of the similarity estimate. The finite sum will allow the rest of the
proof to take place in the continuous functional calculus of one element.

\begin{lemma}\label{weight}
For $s>r(a)$ there is $y\ge 1$ such that $a^*ya\le s^2y$.
\end{lemma}
\begin{proof}
Set $b=a/s$. By the spectral radius formula there is $k\ge1$ with
$\norm{b^k}\le1$. Put $y=\sum_{j=0}^{k-1}(b^j)^*b^j$. The first term is
$1$, and $b^*yb=y-1+(b^k)^*b^k\le y$.
\end{proof}

\section{A triangular sum of continuous functions}
For a related triangular elimination argument see \cite[Lemma 2.1]{LS}.
The weight in Lemma~\ref{weight} makes $y^{1/2}ay^{-1/2}$ small,
but undoing the similarity can cost a factor depending on $\norm y$.
We instead split $a$ into a nilpotent part and an error. The error
will factor through the small conjugate, with a loss depending only
on the mesh size $d$. We can then let $d$ decrease even if the
weights become large.
\begin{lemma}\label{mesh}
Suppose $y\ge 1$, $s\ge0$ and $a^*ya\le s^2y$. For $d>0$ and an integer
$n\ge1$ with $nd\ge\norm y$, there is $N$ in the two-sided ideal generated
by $a$ such that
\[
                  N^{n+1}=0,\qquad \norm{a-N}\le\sqrt{1+d}\,s.
\]
\end{lemma}
\begin{proof}
For $t\in[1,nd]$ put $r_{-1}(t)=d$ and, for $j\ge0$, set
\[
 r_j(t)=\min\{d,\max\{0,t-jd\}\},\qquad
 f_j(t)=r_{j-1}(t)/d,\qquad g_j(t)=r_j(t)/t.
\]
The number $r_j(t)$ is the length of $[0,t]\cap[jd,(j+1)d]$.
Thus $\sum_{j=0}^{n-1}g_j=1$. Also, for $j\le i$,
\[
                g_i(1-f_j)=0:
\]
indeed $r_i(t)>0$ implies $t>id\ge jd$, hence $r_{j-1}(t)=d$.
This includes the constant $r_{-1}$ when $j=0$.

Since $\sigma(y)\subseteq[1,nd]$, we may evaluate all these functions
at $y$ and suppress the argument. Define
\[
           N=\sum_{j=0}^{n-1}(1-f_j)\,a\,g_j . \tag{1}
\]
In the expansion of a power, a nonzero word must have strictly increasing
indices from left to right: adjacent indices $i,j$ with $i\ge j$ give the
zero middle factor $g_i(1-f_j)$. This proves $N^{n+1}=0$.

To estimate the error, set $H=(y/d)^{1/2}$, $K=H^{-1}$, $S=HaK$.
Then $S^*S=K a^*ya K/d\le s^2 1$. With $L_j=f_j K$ and $R_j=H g_j$,
\[
               a-N=\sum_j f_j a g_j=\sum_j L_j S R_j. \tag{2}
\]
All functions of $y$ here are self-adjoint. Pointwise on $\sigma(y)$,
\begin{align*}
 \sum_{j=0}^{n-1} R_j(t)^2
    &=\frac{\sum_{j=0}^{n-1}r_j(t)^2}{dt}\le 1,\\
 \sum_{j=0}^{n-1} L_j(t)^2
    &=\frac{d^2+\sum_{j=0}^{n-2}r_j(t)^2}{dt}\le 1+d/t\le 1+d,
\end{align*}
since $0\le r_j\le d$ and $\sum_jr_j=t$. By continuous functional calculus,
$\norm{\sum_j L_jL_j^*}\le1+d$ and $\norm{\sum_j R_j^*R_j}\le1$.
The row, diagonal and column in (2) therefore give
\[
 \norm{a-N}\le\norm{\sum_j L_jL_j^*}^{1/2}\norm S
                 \norm{\sum_j R_j^*R_j}^{1/2}\le \sqrt{1+d}\,s.
\]
Here the first inequality is just submultiplicativity in the matrix algebra
and the $C^*$-identity for the row and column, padded with zeros.
\end{proof}

\section{Proof of the distance estimate}\label{sec:distance}
\begin{proof}[Proof of Theorem~\ref{distance}]
Work in the forced unitization $A^+$, where $A$ is an isometrically
embedded ideal. Given $R>r(a)$, choose $r(a)<s<R$. Take the weight $y$
from Lemma~\ref{weight}, put $d=R/s-1$ and choose $n$ so that $nd\ge\norm y$.
Lemma~\ref{mesh} gives a nilpotent $N$ with
\[
                \norm{a-N}\le\sqrt{1+d}\,s=\sqrt{Rs}<R.
\]
Formula (1) shows directly that $N\in A$. Equivalently, every nilpotent
of $A^+$ belongs to $A$, since its image under the scalar quotient
$A^+\to\C$ is nilpotent and hence zero. Taking the infimum and letting
$R$ decrease to $r(a)$ proves the assertion. For a scalar $a$, the only
nilpotent is zero, giving equality.
\end{proof}

\paragraph{Order and dependence on the weight.}
One may take $n=\lceil\norm y/d\rceil$. The size of the weight can be large:
the proof makes no uniform claim about the order for a fixed approximation
error across elements of a norm ball. For fixed $d$, increasing an admissible
$n$ does not change (1), since the added terms have $g_j=0$ on the spectrum.
On a norm-bounded family of weights $y\ge1$ one can therefore fix a common
$n$. The formula then depends continuously on $a$ and $y$ by continuity
of the functional calculus on a common compact interval.

\section{A uniform estimate near a strict constraint}\label{sec:stable}

From now until Section~\ref{normsec} both algebras are nonzero and unital, and $\pi$
is unital. Put $J=\ker\pi$. By the open mapping theorem fix $K>0$ such
that each $v\in B$ has a preimage of norm at most $K\norm v$.

Suppose a lift satisfies a strict inequality $\norm H<1$. Ordinary
norm continuity allows a perturbation of size $1-\norm H$, which
could shrink at every step along a path. The quotient, by contrast,
will have a fixed margin. We need a way to use that margin upstairs.
The next lemma does this for perturbations whose effect on each
fixed element of the kernel tends to zero on the indicated side.

For a net $(V_i)$ in $A$ and $H\in A$, write $V_i\to_J H$ if
$\norm{j(V_i-H)}\to0$ for all $j\in J$. This is a one-sided condition.
On bounded nets it is preserved by sums and products: for the latter use
\[
 j(V_iW_i-HG)=j(V_i-H)W_i+(jH)(W_i-G)
\]
and $jH\in J$. We will impose the condition separately on adjoints.

\begin{lemma}\label{stable}
Suppose $\norm H<1$, $\norm{\pi H}<D<1$, the $V_i$ are self-adjoint,
$V_i\to_J H$, and eventually
\[
                 \norm{V_i-H}<\frac{1-D}{4K}.
\]
Then eventually $\norm{V_i}<1$. The permitted perturbation size does
not depend on $1-\norm H$.
\end{lemma}
\begin{proof}
For each $k\ge0$ choose $a_k$ lifting $\pi(H^k)$ with
$\norm{a_k}\le K D^k$. Since $H^k-a_k\in J$, eventually
\begin{equation}\label{power}
 \norm{H^k(V_i-H)}
 \le \norm{(H^k-a_k)(V_i-H)}+\norm{a_k}\norm{V_i-H}
 \le \tfrac12(1-D)D^k .
\end{equation}
Only finitely many such estimates will be used at a time. Choose
$p=2^m$ so large that $\norm H^p<1/2$. Take $i$ late enough that
\eqref{power} holds for $0\le k<p$. Write $V=V_i$ and $M=\norm V$.
If $M\ge1$, then
\begin{align*}
 \norm{V^p-H^p}
 &=\left\|\sum_{k=0}^{p-1} H^k(V-H)V^{p-1-k}\right\|\\
 &\le \tfrac12(1-D)\sum_{k=0}^{p-1}D^k M^{p-1-k}
 \le \tfrac12(1-D^p)M^p .
\end{align*}
Successive applications of the $C^*$-identity give
$\norm{V^p}=M^p$ because $V$ is self-adjoint and $p$ is a power of two.
Thus $M^p<1/2+M^p/2$, contradicting $M\ge1$.
\end{proof}

The integer $p$ and the point in the net after which the estimates
hold may depend on the lift. The upper bound $(1-D)/(4K)$ is uniform
as long as the quotient inequality holds. This distinction permits us
to pass from a single displacement to a path.

\section{Transfer between endpoint lifts}\label{sec:transfer}
We use the same device for proximity and for powers. A test with
$k=1$ keeps the new lift near a prescribed centre $c$; a test with
$c=0$ bounds a power. Only the endpoint of the path has to be lifted
subject to all the tests. We do not construct a continuous choice of
lifts along the path.
\begin{proposition}\label{walk}
Let $q:[0,1]\to B$ be continuous with $q(0)=\pi x_0$. Fix finitely
many triples $(k,c,r)$ with $k\ge1$, $c\in A$ and $r>0$. Suppose that
for each triple
\[
 \norm{x_0^k-c}<r,\qquad \norm{q(t)^k-\pi c}<r\quad(0\le t\le1).
\]
Then there is $y\in A$ such that $\pi y=q(1)$ and
$\norm{y^k-c}<r$ for all the triples.
\end{proposition}
\begin{proof}
If the list is empty, any lift of $q(1)$ proves the assertion. Otherwise,
for each listed triple let
\[
 \mu_{k,c,r}=r-\max_{0\le t\le1}\norm{q(t)^k-\pi c}>0,
 \qquad \mu=\min_{(k,c,r)}\mu_{k,c,r}>0.
\]
Put $Q=\max_t\norm{q(t)}$ and $M=\max(1,Q)$. By uniform continuity,
choose a partition $0=t_0<\cdots<t_N=1$ fine enough that the
piecewise-linear interpolation $p$ through the values $q(t_i)$ satisfies
\[
 \sup_t\norm{p(t)-q(t)}<
 \min_{(k,c,r)}\frac{\mu}{2kM^{k-1}}.
\]
Indeed, on each subinterval $p(t)$ is a convex combination of its
endpoint values, so its distance from $q(t)$ is bounded by the
oscillation of $q$ there. Also $\norm{p(t)}\le Q$, and telescoping
powers shows that
\[
 \norm{p(t)^k-\pi c}<r-\mu/2
 \quad\text{for every listed triple and every }t.
\]
The path $p$ has finite length
$V=\sum_{i=0}^{N-1}\norm{q(t_{i+1})-q(t_i)}$.
Further subdivision along its linear segments preserves this length.

Choose
\[
 L>\max\{\norm{x_0}+4KV,\ \max_t\norm{p(t)}\}.
\]
The order of these choices is essential. The original continuous
path need not have finite length. We first replace it by a polygon
that stays inside the tests, fix its length $V$ and hence the bound
$L$, and only then refine the polygon. Thus making the steps smaller
will not enlarge the ball on which we estimate the power maps.
Call a lift satisfying all the strict power inequalities and $\norm x<L$
admissible.
For a fixed test put
\[
 F(x)=(x^k-c)/r,\qquad H(x)=F(x)^*F(x).
\]
Then $\norm{H(x)}<1$ is the test. On the quotient path $p$, compactness
and the retained strict margin give $D<1$ with $\norm{\pi H(x)}<D$
for every $x$ mapping to any point of $p$. Indeed
$\pi F(x)=(p(t)^k-\pi c)/r$ if $\pi x=p(t)$.

On the ball of
radius $L+1$, $H$ is uniformly continuous. More explicitly, if $x$ is
admissible, $\norm{y-x}<1$, and
$w=k(L+1)^{k-1}\norm{y-x}/r$, then both $x,y$ lie in that ball and
telescoping the difference of powers gives
\[
 \norm{F(y)-F(x)}\le w,\qquad \norm{H(y)-H(x)}\le w(2+w).
\]
Choose $0<\eta\le1$ so that $\norm{y-x}<\eta$ implies the smallness
condition of Lemma~\ref{stable} for every test, using its own $D$.

Subdivide each linear segment of $p$ further so that consecutive values
$p(s_i)$ and $p(s_{i+1})$ satisfy
$\norm{p(s_{i+1})-p(s_i)}<\eta/(4K)$, including all original vertices.
Suppose $\pi x=p(s_i)$ and $x$ is admissible. Choose $d$ lifting
$p(s_{i+1})-p(s_i)$ with
$\norm d\le K\norm{p(s_{i+1})-p(s_i)}$. Let $(e_\lambda)$ be a positive
contractive approximate unit of $J$. Put $u_\lambda=1-e_\lambda$ and
\[
                      y_\lambda=x+u_\lambda d u_\lambda .
\]
Then $\pi y_\lambda=p(s_{i+1})$ and
$\norm{y_\lambda-x}\le4\norm d<\eta$. For every
$j\in J$, $ju_\lambda\to0$. Thus $y_\lambda\to_J x$ and
$y_\lambda^*\to_J x^*$, since $u_\lambda^*=u_\lambda$. The product rule
gives $H(y_\lambda)\to_J H(x)$ for every test. Lemma~\ref{stable} makes
$y_\lambda$ satisfy all the power tests for sufficiently late
approximate-unit indices. The norm clause in admissibility is checked
separately by the cumulative length bound below, so choose one such lift
as the next endpoint. At each step its norm increases by at most
$4K\norm{p(s_{i+1})-p(s_i)}$. The total length of the refined polygon
is still $V$, hence every selected lift has norm at most
$\norm{x_0}+4KV<L$. Induction reaches an admissible lift over $p(1)=q(1)$.
\end{proof}

\section{A cutoff with a prescribed return path}\label{sec:return}
In the preceding argument the polygon only had to satisfy finitely
many inequalities. Here we need a path on which \emph{every} point
is quasinilpotent, so that we can choose the next power test after
the path is known. We interpolate between positive weights rather
than between the elements they produce.
Write $N(a,v)$ for (1) with $y=v$ and $d=1$. Lemma~\ref{mesh} gives,
for $v\ge1$, $a^*va\le s^2v$ and any integer $n\ge\norm v$,
\begin{equation}\label{cut}
 N(a,v)^{n+1}=0,\qquad \norm{N(a,v)-a}\le\sqrt2\,s.
\end{equation}
The same $n$ works for $\pi v$, so functional calculus gives
$\pi N(a,v)=N(\pi a,\pi v)$. Local boundedness of the weights suffices
for continuity at every positive parameter.
\begin{lemma}\label{return}
If $r(b)=0$, $s>0$, $\pi y=b$ and $\norm{y^d}<s^d$ for some $d\ge1$,
there is a nilpotent $x'$ with $\norm{x'-y}\le\sqrt2\,s$. Its image
can be joined to $b$ by a path of quasinilpotents within $2\sqrt2\,s$ of $b$.
\end{lemma}
\begin{proof}
Put $z=y/s$, $v=\sum_{i=0}^{d-1}(z^i)^*z^i$. Then $v\ge1$ and
$z^*vz=v-1+(z^d)^*z^d\le v$. Take $x'=N(y,v)$. For $t>0$ consider
the convex sets
\[
            W_t=\{w\ge1:b^*wb\le t^2 w\}.
\]
Each is nonempty by the same finite sum applied to $b/t$, using the
spectral radius formula. At any $t>0$, a member of $W_{t/2}$ works
throughout a neighborhood. On a neighborhood of $2s$ contained in
$(s,\infty)$ use the constant weight $\pi v\in W_s$. Cover the
remaining points of $(0,2s]$ by neighborhoods omitting $2s$, each
with its own feasible constant weight. Take a locally finite partition
of unity subordinate to this cover. The weighted average $w(t)$ is
continuous and belongs to $W_t$ by convexity. At $2s$ only the weight
$\pi v$ contributes, so $N(b,w(2s))=N(\pi y,\pi v)=\pi x'$.
Follow $N(b,w(t))$ from $2s$ down to zero and set the last value
equal to $b$. Formula \eqref{cut} proves continuity at zero and the
distance estimate, even if the weights diverge at zero. The first value is exactly $\pi x'$.
\end{proof}

\section{Constructing a single quasinilpotent lift}\label{sec:iteration}
\begin{proposition}\label{existence}
Let $\pi:A\to B$ be a surjective unital $*$-homomorphism between nonzero
unital complex $C^*$-algebras, and let $b\in B$ satisfy $r(b)=0$.
There is $a\in A$ such that $\pi a=b$ and $r(a)=0$.
\end{proposition}
\begin{proof}
Fix $b$ as in the proposition. A stage consists of a quasinilpotent
$x\in A$ and a continuous path $q$ of quasinilpotents from $\pi x$ to $b$.
Its radius is $\Delta=\max_t\norm{q(t)-b}$. A test $(k,C)$, $k\ge1$,
is valid at the stage if
\[
            \max\{\norm{x^k},\max_t\norm{q(t)^k}\}<C.
\]
For every $s>0$ there is $d\ge1$ such that $(d,s^d)$ is valid.
Indeed, at each point of the path some power has norm strictly below
the corresponding power of $s$. The inequality holds in a neighborhood.
Choose a finite subcover and take a common multiple of the exponents,
including one for $x$. Submultiplicativity and compactness give the claim.

\begin{lemma}\label{step}
Given a stage, a finite list of valid tests and $\varepsilon>0$, there
is a new stage $(x',q')$ of radius at most $\varepsilon$, retaining
all the tests, with $\norm{x'-x}\le2\Delta+\varepsilon$.
\end{lemma}
\begin{proof}
For each test choose a smaller $C'$ for which it is still valid.
Put $R=\norm x+2\Delta+\varepsilon$. Choose $\eta>0$ so that for every
listed test, elements $z,y$ of norm at most $R$ with
$\norm{z-y}<\eta$ and $\norm{y^k}<C'$ satisfy $\norm{z^k}<C$.
This follows from $\norm{z^k-y^k}\le kR^{k-1}\norm{z-y}$. Also
require every point of the $\eta$-ball about $b$ to satisfy the original
tests, since $b=q(1)$.

Choose $s>0$ with $2\sqrt2\,s<\min(\eta,\varepsilon/2)$ and take
$d$ as above. Apply Proposition~\ref{walk} to $q$, starting at $x$,
with the tightened tests, the additional test $(d,s^d)$ and the
distance test $\norm{y-x}<2\Delta+\varepsilon/2$. The latter is valid
because $\norm{q(t)-\pi x}\le2\Delta$. The resulting $y$ maps to $b$.
Lemma~\ref{return} gives $x'$ and $q'$. Both $x'$ and $y$ have norm
at most $R$; the choice of $\eta$ gives the tests on both $x'$ and $q'$.
\end{proof}

\noindent\emph{Iteration.}
There are two kinds of power tests in this argument. The test
$(d,s^d)$ in the proof of Lemma~\ref{step} is temporary: we need it
on the exact lift $y$ to perform the cutoff. The tests we now add
to the list are permanent. Each controls one fixed power at every
later stage, so that we can pass it to a norm limit.

Start at $x=0$, $q(t)=tb$. One application with an empty list gives
a stage $(x_0,q_0)$ of radius at most one, regardless of $\norm b$.
At stage $j\ge0$ of radius at most $2^{-j}$ add a valid test
$(d_j,2^{-jd_j})$.
Apply Lemma~\ref{step} with $\varepsilon=2^{-j-1}$ and the entire list.
Since $\norm{x_{j+1}-x_j}\le3\cdot2^{-j}$ and $A$ is complete,
the sequence has a limit $a$.
The radii give $\norm{\pi x_j-b}\le2^{-j}$, so $\pi a=b$.
For each fixed $j$, $\norm{a^{d_j}}\le2^{-jd_j}$
by continuity. Hence $r(a)\le2^{-j}$ for every $j$, as required.
\end{proof}

\section{Norm attainment and removal of units}\label{normsec}
\begin{proof}[Completion of the proof of Theorem~\ref{main}]
If $b=0$ take zero. Otherwise form the forced unitizations and the
unital surjection
\[
\pi^+:A^+\to B^+,\qquad \pi^+(\lambda,x)=(\lambda,\pi x).
\]
Apply Proposition~\ref{existence} to $\pi^+$ and $(0,b)$. It gives
$\widetilde a\in A^+$ with $\pi^+\widetilde a=(0,b)$ and
$r(\widetilde a)=0$. Its scalar coordinate is zero, so identify it with
$a\in A$ satisfying $\pi a=b$ and $r(a)=0$. Put
$J=\ker\pi^+=\{0\}\oplus\ker\pi$, $s=\norm b$ and $x=a/s$.
Write
\[
  e=(x^*x-1)_+,\qquad z=\sum_{n=0}^{\infty}(x^n)^*e x^n,
  \qquad y=1+z .
\]
Functional calculus gives $\pi^+ e=0$ since $\norm{\pi^+ x}=1$.
The series converges absolutely: $\norm{x^n}\le2^{-n}$ for all
sufficiently large $n$ by the spectral radius formula. Thus $z\ge0$,
$z\in J$, and $z=e+x^*zx$. As $x^*x\le 1+e$,
\[
                 x^*yx=x^*x+x^*zx\le1+z=y.
\]
Let $u=y^{1/2}$. It is invertible and $\pi^+ u=1$. Consequently
$a'=uau^{-1}$ belongs to the ideal $A$ of $A^+$, still lifts $b$
and has the same spectrum as $a$ in $A^+$.
Conjugating $a^*ya\le s^2y$ by $u^{-1}$ gives
$(a')^*a'\le s^2 1$, so $\norm{a'}\le s$. Contractivity gives equality.
\end{proof}

\begin{corollary}\label{perturb}
Let $\pi:A\to B$ be as in Theorem~\ref{main} and $x\in A$ with
$r(\pi x)=0$. There is a single $y\in\ker\pi$ such that
\[
       r(x+y)=r(\pi x), \qquad \norm{x+y}=\norm{\pi x}.
\]
For every $\varepsilon>0$ there is a nilpotent $n\in A$ with
\[
  \norm{\pi x-\pi n}\le \norm{x+y-n}<\varepsilon .
\]
\end{corollary}
\begin{proof}
Apply Theorem~\ref{main} to $\pi x$ and put $y=a-x$. The distance
estimate in Theorem~\ref{distance} gives a nilpotent $n$ within $\varepsilon$ of
$a$. Apply contractivity to $a-n$.
\end{proof}

In particular the choice of $y$ precedes that of $\varepsilon$.
Only the limit is required to lift $\pi x$ exactly: if $\pi x$ is
not nilpotent, no nilpotent $n$ can have $\pi n=\pi x$.

\begin{corollary}
Let $\pi:A\to B$ be as in Theorem~\ref{main} and let $b\in B$ satisfy
$r(b)=0$. For each fixed $m\ge1$ there is a quasinilpotent lift $a$ of $b$
with $\norm{a^j}=\norm{b^j}$ for $1\le j\le m$.
\end{corollary}
\begin{proof}
Identify $B^+$ isometrically with $A^+/\ker\pi^+$. If $b^d=0$, apply
\cite[Theorem 2.2]{LS} to a lift of $(0,b)$ under $\pi^+$ through order
$\max(d,m)$. The resulting lift $a$ has scalar coordinate zero, hence lies in
$A$, and $\norm{a^d}=\norm{b^d}=0$.
Otherwise take a quasinilpotent lift $a_0$ from Theorem~\ref{main}.
In $A^+$ the commuting family $a_0,\ldots,a_0^m$ satisfies
$r(a_0^j)=0<\norm{b^j}$ for each $1\le j\le m$. By \cite[Theorem 1]{O}
there is one invertible $u\in 1+\ker\pi^+$ with
$\norm{u a_0^j u^{-1}}=\norm{b^j}$ for all these $j$.
Then $a=u a_0u^{-1}$ belongs to the ideal $A$, maps to $b$ and has
spectral radius zero. The choice of $a$ may depend on $m$.
\end{proof}
\section{Formal statements}
In \texttt{CStarApprox.lean}, the theorems
\texttt{distance\_nilpotents} and
\texttt{quasinilpotent\_closure} quantify over an arbitrary
\texttt{NonUnitalCStarAlgebra}. The function \texttt{positivePower b n}
is the product of $n+1$ copies of $b$; the proof checks its compatibility
with powers in the unitization. The spectral radius is computed there,
and distance is Mathlib's \texttt{Metric.infDist} in $A$.
The supporting modules are \texttt{CStarWeight}, \texttt{CStarRamp},
\texttt{CStarRow}, \texttt{CStarCut} and \texttt{CStarUnit}.
The remarks on continuity and sharpness are separate from the two formal
statements. The final finite-list corollary is a paper deduction, not part of the Lean statements.

\paragraph{Scope and verification.}
The formal lifting theorem concerns the norm of the lift itself. No assertion that
one lift preserves all power norms is made. The Lean 4.22.0 declaration
\texttt{Recut.quasinilpotent\_lift} in \texttt{CStarLift.lean}
uses Mathlib at
\href{https://github.com/leanprover-community/mathlib4/tree/79e94a093aff4a60fb1b1f92d9681e407124c2ca}{revision \texttt{79e94a093aff}}.
The distance constraint and the finite power tests are combined in
\texttt{Recut.ordinary}.

The declaration \texttt{Recut.kernel\_perturbation} in
\texttt{CStarPerturbation.lean} verifies the kernel formulation
and both strict approximation bounds. The sources include a clean-build
script and axiom reports.

\paragraph{Data and methods.}
The \href{https://github.com/liushanshan999/invariant-subspace-lattices/tree/3e18114d8d5091d58bd8a8c5a93e1d38b5d295ae}{archived project revision (3e18114)} contains the original preprints
and formal proofs.

The \href{https://arxiv.org/src/2612.28857v1}{ancillary files for arXiv:2612.28857v1}
contain the Lean sources. OpenAI Codex (OpenAI) assisted in constructing
proofs and writing Lean code. To check the formal statements, run
\texttt{verify\_cstar\_lift.py} as described in the ancillary README.
The script builds the project modules in a fresh directory and checks
the reported axiom dependencies.

\par\smallskip\noindent\textbf{Declaration of generative AI and AI-assisted technologies.}
This research used the generative AI tool OpenAI Codex to assist in
analyzing mathematical problems, exploring proof strategies, developing
mathematical constructions and proofs, carrying out formal verification
in Lean, searching the literature, and drafting and revising the manuscript.
The formal proofs and verification scripts are provided as supplementary
materials to facilitate independent verification and reproduction.

\smallskip\noindent\textbf{Author responsibility.}
The authors assume full academic responsibility for the final content of
this manuscript, including its mathematical conclusions, proofs, references,
and related disclosures.


\begin{thebibliography}{9}
\bibitem{AS} C. Apostol and N. Salinas,
Nilpotent approximations and quasinilpotent operators,
\emph{Pacific J. Math.} \textbf{61} (1975), 327--337.
\href{https://doi.org/10.2140/pjm.1975.61.327}{doi:10.2140/pjm.1975.61.327}.
\bibitem{M} L. W. Marcoux,
Five Hilbert space problems in operator algebras,
\emph{Complex Anal. Oper. Theory} \textbf{16} (2022), article 116.
\href{https://doi.org/10.1007/s11785-022-01296-7}{doi:10.1007/s11785-022-01296-7}.
\bibitem{AP} C.~A. Akemann and G.~K. Pedersen,
Ideal perturbations of elements in $C^*$-algebras,
\emph{Math. Scand.} \textbf{41} (1977), 117--139.
\bibitem{LS} T.~A. Loring and T. Shulman,
\href{https://nyjm.albany.edu/j/2012/18-20.html}{Noncommutative semialgebraic sets in nilpotent variables},
\emph{New York J. Math.} \textbf{18} (2012), 361--372.
\bibitem{MSW} G.~J. Murphy, M.~R.~F. Smyth and T.~T. West,
\href{https://www.mathnet.ru/eng/znsl2996}{2.2. The spectral radius formula in quotient algebras},
\emph{Zap. Nauchn. Sem. LOMI} \textbf{81} (1978), 41;
\emph{J. Soviet Math.} \textbf{26} (1984), 2113.
\bibitem{O} T.~A. Loring and T. Shulman,
\href{https://arxiv.org/abs/1007.4655}{A generalized spectral radius formula and Olsen's question},
arXiv:1007.4655.
\bibitem{S} D. Somerset, \href{https://mathoverflow.net/q/419802}{Lifting quasi-nilpotent elements in $C^*$-algebras},
MathOverflow, question 419802 (2022).
\bibitem{Legg} D. Legg,
A note on Riesz elements in $C^*$-algebras,
\emph{International Journal of Mathematics and Mathematical Sciences}
\textbf{1} (1978), 93--96.
\href{https://doi.org/10.1155/S0161171278000125}{doi:10.1155/S0161171278000125}.
\bibitem{LTS} Left to Solve, \texttt{@julianibarz},
Lean proof for MathOverflow question 420506, 5 December 2026,
\href{https://github.com/lefttosolve2/open-math-agents/pull/179526}{pull request 179526}.
\bibitem{ACZ} Z. Aznay, F. Chabbabi and H. Zariouh,
A sharp bound for nilpotent approximation in $C^*$-algebras,
\href{https://arxiv.org/abs/2612.27742v1}{arXiv:2612.27742v1} (2026).
\bibitem{West} T. T. West, The decomposition of Riesz operators,
\emph{Proc. London Math. Soc.} (3) \textbf{16} (1966), 737--752.
\end{thebibliography}
\end{document}